\documentclass[12pt,a4paper]{article}%
\usepackage[utf8]{inputenc}
\usepackage{tikz}
\usetikzlibrary{decorations.pathreplacing}
\tikzset{
  v/.style={circle,fill=black,inner sep=0pt,minimum size=4.5pt},
  pt/.style={rectangle,draw=black,fill=white,inner sep=0pt,minimum size=5.5pt},
  ext/.style={line width=1.4pt},
  oth/.style={line width=1.4pt,dash pattern=on 3pt off 2pt},
  lab/.style={font=\footnotesize}
}
\usepackage{hyperref}
\usepackage{upquote}
\hypersetup{hidelinks}
\usepackage{amsmath}
\usepackage{amsfonts}
\usepackage{amssymb}
\newtheorem{theorem}{Theorem}
\newtheorem{lemma}[theorem]{Lemma}
\newtheorem{observation}[theorem]{Observation}
\newtheorem{problem}[theorem]{Problem}

\newtheorem{question}[theorem]{Question}

\newenvironment{proof}[1][Proof]{\noindent\textbf{#1.} }{\ \hfill \rule{0.5em}{0.5em}\bigskip}
\begin{document}

\title{Regular graphs whose list strong chromatic index exceeds the strong
chromatic index}
\author{Martin Knor$^{1}$, Riste \v{S}krekovski$^{2,3}$\\[0.3cm]
{\small $^{1}$ \textit{Slovak University of Technology in Bratislava, Faculty
of Civil Engineering,}}\\{\small \textit{Department of Mathematics, Bratislava, Slovakia}}\\[0.1cm]
{\small $^{2}$ \textit{University of Ljubljana, Faculty of Mathematics and
Physics, Ljubljana, Slovenia}}\\[0.1cm]
{\small $^{3}$ \textit{University of Novo mesto, Faculty of Information
Studies, Novo mesto, Slovenia}}}
\date{}
\maketitle

\begin{abstract}
A strong edge-coloring assigns distinct colors to edges that are adjacent or joined by an edge.
Lu\v{z}ar, M\'{a}\v{c}ajov\'{a}, Sot\'{a}k and \v{S}vecov\'{a} [European J. Combin. 131 (2026) 104243] asked for an infinite family of cubic graphs with strong chromatic index $6$ and larger list strong chromatic index (Problem 6.3), and whether for every $k\geq4$ there is an infinite family of graphs of maximum degree $k$ whose list strong chromatic index exceeds the strong chromatic index (Question 6.5).
We show that for every $k\geq3$ there are infinitely many connected $k$-regular graphs $G$ with
$$
\chi_{s}^{\prime}(G)=\binom{k+1}{2}<\chi_{s,l}^{\prime}(G).
$$
This solves Problem 6.3 and answers Question 6.5 in a stronger form, with connected regular graphs.
As regards cubic graphs, we describe currently the smallest known connected graph $G$ with $\chi_{s}^{\prime}(G)=6<\chi_{s,l}^{\prime}(G)$.
It has 14 vertices.
We also obtain infinitely many connected cubic graphs with $\chi_{s}^{\prime}(G)=7<\chi_{s,l}^{\prime}(G)$.
\end{abstract}



\section{Introduction}

A \emph{strong edge-coloring} of a graph $G$ is an edge-coloring in which every two edges at distance at most $2$ in the line graph of $G$ receive distinct colors.
The least number of colors of such a coloring is the \emph{strong chromatic index} $\chi_{s}^{\prime}(G)$.
In other words, it is the chromatic number of the square of the line graph. 
This notion was introduced by Fouquet and Jolivet \cite{FouquetJolivet}.
A central open problem is the conjecture of Erd\H{o}s and Ne\v{s}et\v{r}il \cite{Erdos, Faudree} that $\chi_{s}^{\prime}(G)\leq\frac{5}{4}\Delta(G)^{2}$ (with a slightly smaller bound for odd $\Delta(G)$).
For subcubic graphs the tight bound $\chi_{s}^{\prime}(G)\leq10$ was proved by Andersen \cite{Andersen} and by Hor\'{a}k, Qing and Trotter \cite{Horak}.

If every edge $e$ has a list $L(e)$ of admissible colors, a strong edge-coloring $\varphi $ with $\varphi(e)\in L(e)$ for all edges is a \emph{strong $L$-edge-coloring}.
The \emph{list strong chromatic index} $\chi_{s,l}^{\prime}(G)$ is the least $t$ such that $G$ has a strong $L$-edge-coloring whenever $\left\vert L(e)\right\vert \geq t$ for all edges.
Dai, Wang, Yang and Yu \cite[Question 4.1]{Dai} asked whether $\chi_{s,l}^{\prime}(G)=\chi_{s}^{\prime}(G)$ for every graph $G$.
In \cite{LMSS}, Lu\v{z}ar, M\'{a}\v{c}ajov\'{a}, Sot\'{a}k and \v{S}vecov\'{a} proved $\chi_{s,l}^{\prime}(G)\leq10$ for subcubic graphs (see also \cite{TangBi}) and answered the question in the negative by an infinite family of connected cubic graphs with $\chi_{s}^{\prime}(G)=5<\chi_{s,l}^{\prime}(G)$.
Independently, Hasanvand \cite{Hasanvand} found similar examples in the language of list square coloring.

Recall that $\chi_{s}^{\prime}(G)\geq2k-1$ for every $k$-regular graph $G$, and the cubic graphs attaining $5$ are exactly the covers of the Petersen graph \cite{LMSkS}.
These cubic examples have the smallest possible strong chromatic index.
The authors of \cite{LMSS} therefore posed the following problem \cite[Problem 6.3]{LMSS}.

\begin{problem}
\label{Prob_63}
Find an infinite family of cubic graphs $G$ with
$$
\chi_{s}^{\prime}(G)=6\quad\text{and}\quad\chi_{s,l}^{\prime}(G)>\chi_{s}^{\prime}(G).
$$
\end{problem}

They also asked whether the two indices can differ for graphs of larger
maximum degree \cite[Question 6.5]{LMSS}.

\begin{question}
\label{Ques_65}Is it true that for a given
integer $k\geq4,$ there is an infinite family of graphs $G$ of maximum degree
$k$ such that $\chi_{s,l}^{\prime}(G)>\chi_{s}^{\prime}(G)$?
\end{question}

The disjoint union of Petersen graph and copies of $K_{4}$ is cubic and has $\chi_{s}^{\prime}=6<7\leq\chi_{s,l}^{\prime}$, since the list strong chromatic index of Petersen graph is $7$ \cite[Theorem 1.7]{LMSS}.
So Problem~{\ref{Prob_63}} is interesting only for connected graphs.
Similarly, for Question \ref{Ques_65} it is natural to ask for connected $k$-regular graphs.
Our main result gives both.
Its case $k=3$ solves Problem \ref{Prob_63}, and its cases $k\geq4$ answer Question \ref{Ques_65}.

\begin{theorem}
\label{Tm_main}
For every integer $k\geq3$ there are infinitely many connected $k$-regular graphs $G$ with $\chi_{s}^{\prime}(G)=\binom{k+1}{2}$ and $\chi_{s,l}^{\prime}(G)>\chi_{s}^{\prime}(G)$.
\end{theorem}

Our graphs are built from two small blocks.
The first forces its two external edges to receive the same color, and the second forces two crossing ``wires'' to receive distinct colors.
Combining them, we simulate a list vertex-coloring of a complete multipartite graph that is $\binom{k+1}{2}$-colorable but not $\binom{k+1}{2}$-choosable.
Kim and Park \cite{KimPark} used a related idea to disprove the List Square Coloring Conjecture.
Replacing the blocks by two others, found by computer search and analyzed by hand, gives infinitely many connected cubic graphs with $\chi_{s}^{\prime}=7<\chi_{s,l}^{\prime}$, see Theorem~{\ref{Tm_seven}} below.

Finally, the smallest cubic graph $G$ with $\chi_{s}^{\prime}(G)=5<\chi_{s,l}^{\prime}(G)$ is the Petersen graph on $10$ vertices.
In the search for the smallest cubic graph $G$ with $\chi_{s}^{\prime}(G)=6<\chi_{s,l}^{\prime}(G)$ we found a graph on $14$ vertices.
It is an open problem whether it is the smallest one.

\section{Preliminaries}
\label{Sec_prelim}

All graphs are finite and simple.
Two distinct edges \emph{conflict} if they are adjacent or joined by an edge. 
Throughout Sections \ref{Sec_prelim} and \ref{Sec_construction}, $k\geq3$ and
$$
s=\binom{k+1}{2}.
$$
For a graph $F$ with lists $L(v)$ on its vertices, an $L$\emph{-coloring} of $F$ is a proper vertex-coloring $c$ with $c(v)\in L(v)$ for all $v$.

\begin{figure}[htb]
\centering
\begin{tikzpicture}[scale=1.15]
\begin{scope}
\node[v] (a0) at (0,0) {}; \node[v] (a1) at (2.4,0) {};
\node[v] (a2) at (1.2,0.9) {}; \node[v] (a3) at (1.2,-0.9) {};
\draw (a0)--(a2)--(a1)--(a3)--(a0) (a2)--(a3);
\draw[ext] (-0.9,0)--(a0); \draw[ext] (a1)--(3.3,0);
\node[lab,below left] at (a0) {$x_0$}; \node[lab,below right] at (a1) {$x_1$};
\node[lab,above] at (a2) {$x_2$}; \node[lab,below] at (a3) {$x_3$};
\node at (1.2,-2.05) {$D$-block};
\end{scope}
\begin{scope}[xshift=6.3cm]
\node[v] (b0) at (0,0) {}; \node[v] (b1) at (1.8,0) {};
\node[v] (b2) at (0.9,0.9) {}; \node[v] (b3) at (0.9,-0.9) {};
\draw (b0)--(b2)--(b1)--(b3)--(b0);
\draw[ext] (-0.9,0)--(b0); \draw[ext] (b1)--(2.7,0);
\draw[oth] (b2)--(0.9,1.6); \draw[oth] (b3)--(0.9,-1.6);
\node[lab,below left] at (b0) {$x_0$}; \node[lab,below right] at (b1) {$x_1$};
\node[lab,above left] at (b2) {$x_2$}; \node[lab,below left] at (b3) {$x_3$};
\node at (0.9,-2.05) {$Q$-block};
\end{scope}
\end{tikzpicture}
\caption{The $D$-block and the $Q$-block for $k=3$, with their external edges drawn thick.
If all edges have the same list of size $s$, the two external edges of the $D$-block get the same color, and in the $Q$-block the external edges at $x_{0},x_{1}$ (solid) get one color and those at $x_{2},x_{3}$ (dashed) another one.}
\label{Fig_blocks}
\end{figure}
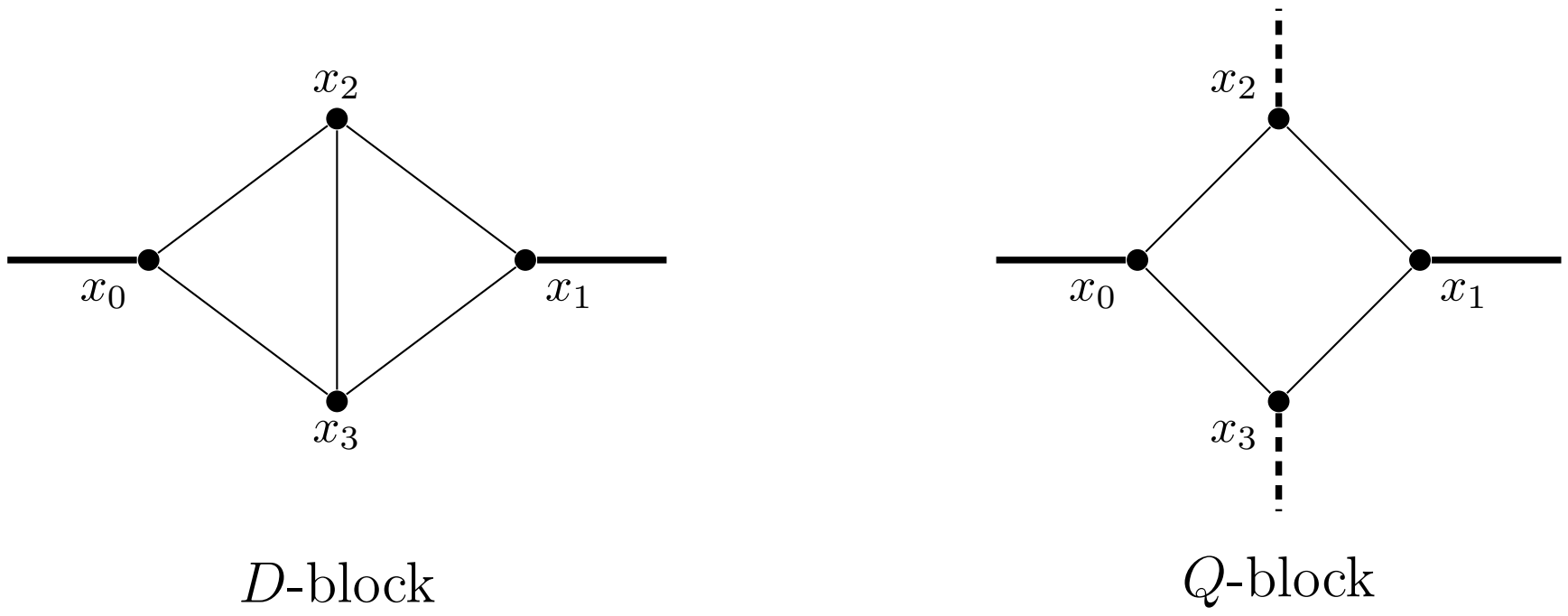

Let $x_{0},\ldots,x_{k}$ be the vertices of $K_{k+1}$.
The $D$\emph{-block} is $K_{k+1}-x_{0}x_{1}$ and its \emph{ports} are $x_{0},x_{1}$.
The $Q$\emph{-block} is $K_{k+1}-\{x_{0}x_{1},x_{2}x_{3}\}$ and its ports are $x_{0},x_{1},x_{2},x_{3}$.
Ports have degree $k-1$ in the block, other vertices have degree $k$.
In our graphs every port is incident with exactly one edge outside the block, its \emph{external edge}, and the edges of the block are \emph{internal}.
In an edge-coloring, for a port $p$ let $\Pi(p)$ denote the set of colors of the internal edges at $p$.
For $k=3$ the $D$-block is the diamond $K_{4}-e$ and the $Q$-block is the $4$-cycle (see Figure \ref{Fig_blocks}).

\begin{lemma}
\label{Lemma_blocks}
Let $B$ be a $D$-block or a $Q$-block in a graph $G$, such that every port of $B$ has exactly one external edge and other vertices of $B$ have no edges outside $B$.
Then the following statements hold.

\begin{itemize}
\item[\textrm{(i)}]
Every two internal edges of $B$ conflict, and every internal edge conflicts with every external edge of $B$.

\item[\textrm{(ii)}]
If $B$ is a $Q$-block, the external edges at $x_{i}$ and $x_{j}$ conflict for $i\in\{0,1\}$ and $j\in\{2,3\}$.

\item[\textrm{(iii)}]
If all internal and external edges of $B$ have the same list of size $s,$ then in every strong $L$-edge-coloring the two external edges of a $D$-block are colored equally, and in a $Q$-block the external edges at $x_{0},x_{1}$ have one color and those at $x_{2},x_{3}$ have another color.
\end{itemize}
\end{lemma}

\begin{proof}
$(i)$
Adjacent edges conflict, so let $ab$ and $cd$ be disjoint internal edges.
The removed edges form a matching, so each of $a,b$ is non-adjacent to at most one of $c,d$, and at most two of the pairs $ac,ad,bc,bd$ are non-edges of $B$.
Hence $ab,cd$ are joined by an edge.
Next, let $e$ be the external edge at a port $p$ and let $ab$ be an internal edge not incident with $p$.
The only vertices of $B$ non-adjacent to $p$ are $p$ and its partner $p^{\prime}$ in the removed matching, so one of $a,b$ is a neighbor of $p$ and $e$ conflicts with $ab$.
\medskip

$(ii)$
The ports $x_{i}$ and $x_{j}$ are adjacent, so their external edges are joined by the edge $x_{i}x_{j}$.
\medskip

$(iii)$
A $D$-block has $s-1$ internal edges.
By $(i)$ they get $s-1$ distinct colors and both external edges get the remaining color.
A $Q$-block has $s-2$ internal edges, so its external edges use the two remaining colors.
By $(ii)$ the external edges at $x_{0},x_{2},x_{1},x_{3}$ form a $4$-cycle of conflicts in this order, which implies the statement.
\end{proof}

By Lemma~{\ref{Lemma_blocks}}$(i)$, a $D$-block with one external edge gives $s$ pairwise conflicting edges, hence $\chi_{s}^{\prime}(G)\geq s$ for every graph $G$ as in the lemma containing a $D$-block.

We will simulate list vertex-coloring of the complete $s$-partite graph $F=K_{3\ast s}$ with all parts of size $3$.
Let $a=\left\lceil s/2\right\rceil $ and let $X,Y,Z$ be disjoint sets of $a$ colors.
In every part, the three vertices get the lists $X\cup Y$, $X\cup Z$ and $Y\cup Z$. If $2a=s+1$, remove one color from every list (the choice is arbitrary).
Denote these lists of size $s$ by $L_{F}$.
Lists of this type were used by Kierstead \cite{Kierstead}, who determined the choice number of complete multipartite graphs with parts of size $3$.
For completeness we include the short proof of the following lemma.

\begin{lemma}
\label{Lemma_F}
The graph $F$ has $\chi(F)=s$ and admits no $L_{F}$-coloring.
\end{lemma}

\begin{proof}
Assume to the contrary that $c$ is an $L_{F}$-coloring.
The three lists in a part have empty intersection, so every part uses at least two colors, and distinct parts use disjoint sets of colors.
Hence at least $2s$ colors are used, all from $X\cup Y\cup Z,$ which has $3a\leq3(s+1)/2<2s$ colors (recall $s\geq6$), a contradiction.
\end{proof}

To extend colorings along chains of blocks, we use walks in Kneser graphs.
For $N\geq2r+1$ let $K(N,r)$ denote the Kneser graph of $r$-subsets of an $N$-set, two subsets being adjacent when disjoint.

\begin{lemma}
\label{Lemma_walks}
For $N\geq2r+1\geq3$ there is an integer $\ell\geq1$ such that every two (not necessarily distinct) vertices of $K(N,r)$ are joined by a walk of length $\ell^{\prime}$ for every $\ell^{\prime}\geq\ell.$
\end{lemma}

\begin{proof}
If $A=S\cup\{a\}$ and $B=S\cup\{b\}$ are $r$-sets, then $\left\vert S\cup\{a,b\}\right\vert =r+1\leq N-r$.
So some $r$-set is disjoint from both $A$ and $B$, and hence $A,B$ are at distance at most $2$.
Changing one element at a time, we see that $K(N,r)$ is connected.
Let $d$ be its diameter.
On the first $2r+1$ elements $0,\ldots,2r$ (taken modulo $2r+1$) the sets $I_{j}=\{j,j+1,\ldots,j+r-1\}$ satisfy $I_{j}\cap I_{j+r}=\emptyset$, and since $r$
and $2r+1$ are coprime, $I_{0},I_{r},I_{2r},\ldots$ is a cycle of odd length $2r+1$.
For vertices $A,B$ we take a shortest walk from $A$ to this cycle, then possibly once around the cycle, and then a shortest walk to $B$.
The two walks obtained have length at most $2d+2r+1$ and their lengths differ by the odd number $2r+1$, so both parities occur. Going back and forth along an edge adds $2$ to the length, so $\ell=2d+2r+1$ has the required property.
\end{proof}

Let $\ell_{0}(N,r)$ be the least $\ell$ as in Lemma~{\ref{Lemma_walks}}, and let $g_{k}$ be the least integer $g\geq1$ with $2g+1\geq\ell_{0}(s-1,k-1)$.
Notice that $s-1\geq2(k-1)+1$.
The Kneser graph $K(5,2)$ is the Petersen graph, which has diameter $2$ and girth $5$.
Every two vertices are joined by walks of lengths $4$ and $5$, while there is no closed walk of length $3.$ So $\ell_{0}(5,2)=4$ and $g_{3}=2$.
For $k\geq4$ we have $s-1-3(k-1)=(k-1)(k-4)/2\geq 0$, so every two $(k-1)$-subsets of a set of size $s-1$ have a common disjoint $(k-1)$-subset.
Hence every two vertices of $K(s-1,k-1)$ are joined by a walk of length $2$, and by a walk of any length $\ell\geq3$ (make $\ell-2$ arbitrary steps first).
So $\ell_{0}(s-1,k-1)=2$ and $g_{k}=1$.

\section{Regular graphs with strong chromatic index \texorpdfstring{$\binom{k+1}{2}$}{(k+1 choose 2)}}
\label{Sec_construction}

We construct a graph purely from $D$-blocks and $Q$-blocks, connected by external edges.
The blocks are organized into cyclic routes, which cross at $Q$-blocks.
Sequences of $D$-blocks between $Q$-blocks are chains.
A chain of $D$-blocks carries one color along a route, while a $Q$-block shared by two routes forces their colors to be distinct.
The vertices of an original graph $F=K_{3*s}$ will be blown up to collections of routes called zones, and original edges correspond to junctions of single $Q$-blocks.

Now we describe it formally.
Let $g\geq g_{k}$.
A \emph{route} is a cyclic sequence of \emph{visits} to $Q$-blocks.
Every $Q$-block is visited by exactly two distinct routes, each of them only once. One route enters at $x_{0}$ and leaves at $x_{1}$, the other enters at $x_{2}$ and leaves at $x_{3}$.
Between two consecutive visits of a route $R$ we insert a \emph{chain} of $g$ $D$-blocks, each entered at $x_{0}$ and left at $x_{1}$.
Thus $g+1$ edges join in series the port where $R$ leaves the first $Q$-block, the $D$-blocks of the chain, and the port where $R$ enters the next $Q$-block.
These edges are the \emph{external edges of} $R$.

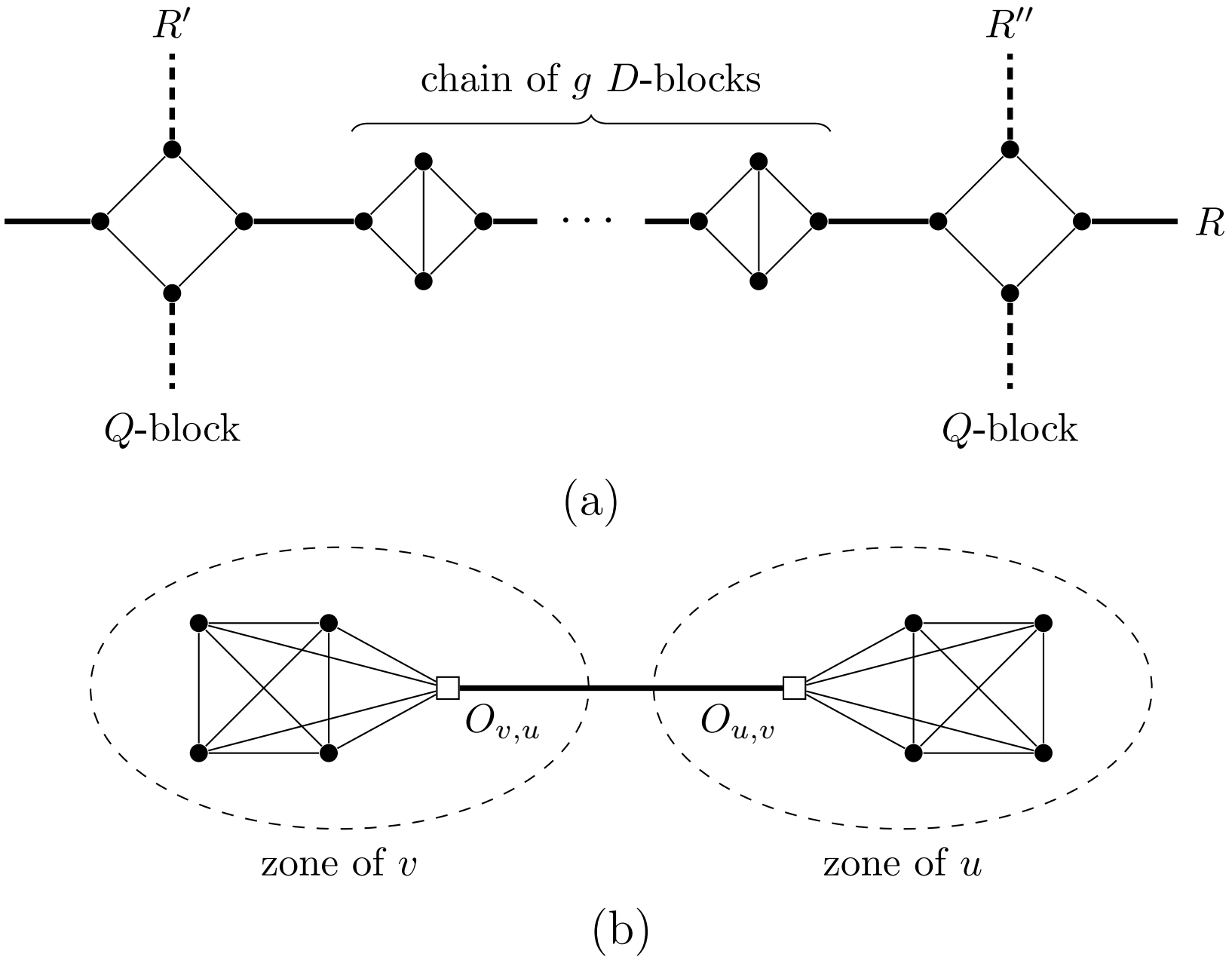
\begin{figure}[htb]
\centering
\begin{tikzpicture}[scale=1.05]
\node[v] (a0) at (0,0) {}; \node[v] (a2) at (0.6,0.6) {};
\node[v] (a1) at (1.2,0) {}; \node[v] (a3) at (0.6,-0.6) {};
\draw (a0)--(a2)--(a1)--(a3)--(a0);
\node[v] (b0) at (2.2,0) {}; \node[v] (b2) at (2.7,0.5) {};
\node[v] (b3) at (2.7,-0.5) {}; \node[v] (b1) at (3.2,0) {};
\draw (b0)--(b2)--(b1)--(b3)--(b0) (b2)--(b3);
\node[v] (c0) at (5.0,0) {}; \node[v] (c2) at (5.5,0.5) {};
\node[v] (c3) at (5.5,-0.5) {}; \node[v] (c1) at (6.0,0) {};
\draw (c0)--(c2)--(c1)--(c3)--(c0) (c2)--(c3);
\node[v] (d0) at (7.0,0) {}; \node[v] (d2) at (7.6,0.6) {};
\node[v] (d1) at (8.2,0) {}; \node[v] (d3) at (7.6,-0.6) {};
\draw (d0)--(d2)--(d1)--(d3)--(d0);
\draw[ext] (-0.8,0)--(a0); \draw[ext] (a1)--(b0); \draw[ext] (b1)--(3.65,0);
\draw[ext] (4.55,0)--(c0); \node at (4.1,0) {$\cdots$};
\draw[ext] (c1)--(d0); \draw[ext] (d1)--(9.0,0);
\draw[oth] (a2)--(0.6,1.4); \draw[oth] (a3)--(0.6,-1.4);
\draw[oth] (d2)--(7.6,1.4); \draw[oth] (d3)--(7.6,-1.4);
\node[lab,right] at (9.0,0) {$R$};
\node[lab,above] at (0.6,1.4) {$R^{\prime}$};
\node[lab,above] at (7.6,1.4) {$R^{\prime\prime}$};
\draw[decorate,decoration={brace,amplitude=4pt}] (2.1,0.75)--(6.1,0.75)
  node[midway,above=4pt,lab] {chain of $g$ $D$-blocks};
\node[lab] at (0.6,-1.75) {$Q$-block};
\node[lab] at (7.6,-1.75) {$Q$-block};
\node at (4.1,-2.35) {(a)};
\end{tikzpicture}
\qquad
\begin{tikzpicture}[scale=0.95]
\foreach \i/\x/\y in {1/0/1.2,2/1.2/1.2,3/1.2/0,4/0/0}
  \node[v] (A\i) at (\x,\y) {};
\foreach \i/\x/\y in {1/6.6/1.2,2/7.8/1.2,3/7.8/0,4/6.6/0}
  \node[v] (B\i) at (\x,\y) {};
\draw (A1)--(A2)--(A3)--(A4)--(A1)--(A3) (A2)--(A4);
\draw (B1)--(B2)--(B3)--(B4)--(B1)--(B3) (B2)--(B4);
\node[pt] (Ov) at (2.3,0.6) {}; \node[pt] (Ou) at (5.5,0.6) {};
\foreach \i in {1,2,3,4} { \draw (Ov)--(A\i); \draw (Ou)--(B\i); }
\draw[ext] (Ov)--(Ou);
\node[lab,below right] at (Ov) {$O_{v,u}$}; \node[lab,below left] at (Ou) {$O_{u,v}$};
\draw[dashed] (1.3,0.6) ellipse (2.3 and 1.3);
\draw[dashed] (6.5,0.6) ellipse (2.3 and 1.3);
\node[lab] at (1.3,-1.0) {zone of $v$};
\node[lab] at (6.5,-1.0) {zone of $u$};
\node at (3.9,-1.65) {(b)};
\end{tikzpicture}
\caption{(a)
Part of a route $R$ for $k=3$.
The thick external edges of $R$ all get the same color.
At each $Q$-block, $R$ crosses another route, whose external edges (dashed) get a different color.
(b)
A schematic view of the zones of two adjacent vertices $u,v$ of $F$, showing only four auxiliary routes and one output route in each zone.
Every vertex stands for a route (circles for auxiliary routes, squares for output routes), and every edge for a $Q$-block visited by its two routes.
The thick edge is the junction of $uv$.}
\label{Fig_construction}
\end{figure}

For every vertex $v$ of $F$ the \emph{zone} of $v$ consists of $s-1$ \emph{auxiliary routes} $A_{v,1},\ldots,A_{v,s-1}$ and an \emph{output route} $O_{v,w}$ for every neighbor $w$ of $v$.
So a zone contains $(s-1)+(3s-3)$ routes.
For every pair of auxiliary routes of the zone and every pair of an auxiliary and an output route of the zone we add a $Q$-block visited by these two routes.
For every edge $uv$ of $F$ we add a \emph{junction}, a $Q$-block visited by $O_{u,v}$ and $O_{v,u}$.
The order of visits on every route is arbitrary. Denote the resulting graph by $G=G_{k}(g)$, see Figure~{\ref{Fig_construction}}.

Now we define the lists.
The external edges of routes of the zone of $v$, all edges of the $D$-blocks on their chains, and the internal edges of the $Q$-blocks of the zone get the list $L_{F}(v)$.
The internal edges of junctions get arbitrary lists of size $s$.
Denote this list assignment by $L$.

\begin{observation}
\label{Obs_basic}
The graph $G_{k}(g)$ is a simple connected $k$-regular graph, and every block of it satisfies the assumptions of Lemma~{\ref{Lemma_blocks}}.
\end{observation}

\begin{proof}
Every vertex is a non-port vertex of a block or a port with one external edge, so $G$ is $k$-regular.
Every route has at least two visits (an auxiliary route has $s-2+\deg_{F}(v)$ of them and an output route has $s$), and the two routes at a $Q$-block are distinct and visit it once.
Hence the four external edges of a $Q$-block lead to four distinct $D$-blocks.
Thus no edge joins two vertices of one block, so $G$ is simple.

Every route is connected, two auxiliary routes of a zone share a $Q$-block and every output route shares one with an auxiliary route.
So zones are connected and junctions connect the zones along the edges of the connected graph $F$.
Consequently, $G_k(g)$ is a connected graph.
\end{proof}

The lists $L$ are chosen so that a strong $L$-edge-coloring of $G_{k}(g)$ would carry an $L_{F}$-coloring of $F$.
Every zone would select one color of its list, and the junctions would make adjacent zones select distinct colors.
Since $F$ has no $L_{F}$-coloring, we obtain the following.

\begin{lemma}
\label{Lemma_noL}
The graph $G_{k}(g)$ has no strong $L$-edge-coloring.
\end{lemma}

\begin{proof}
Assume to the contrary that $\varphi$ is a strong $L$-edge-coloring.
We will show that $\varphi$ induces an $L_{F}$-coloring of $F$, which contradicts
Lemma~{\ref{Lemma_F}}.
We first show that every route behaves like a wire which carries a single color.

\medskip

\noindent\textbf{Claim A.}
\emph{All external edges of a route $R$ have the same color $\varphi(R)$.}
\smallskip

\noindent
Let $R$ belong to the zone of $v$.
Two consecutive external edges of $R$ are the external edges of a $D$-block on a chain of $R,$ or the external edges of $R$ at a $Q$-block visited by $R$.
In the first case, and in the second case when the $Q$-block belongs to the zone of $v$, all internal and external edges of the block have the list $L_{F}(v)$, so the two edges are colored equally by Lemma~{\ref{Lemma_blocks}}$(iii)$.
Every $Q$-block visited by $R$ belongs to the zone, except the junction when $R$ is an output route.
There we cannot use Lemma~{\ref{Lemma_blocks}}$(iii)$.
But removing the junction visit from the cyclic sequence of external edges of $R$ leaves a path, along which consecutive edges are colored equally.
This establishes Claim~A.

\medskip

We next identify the color carried by the output routes of a zone.

\medskip

\noindent\textbf{Claim B.}
\emph{For every vertex $v$ of $F$ all output routes of the zone of $v$ have the same color $c(v)\in L_{F}(v)$.}
\smallskip

\noindent
Every two auxiliary routes of the zone of $v$ share a $Q$-block, so by Lemma~{\ref{Lemma_blocks}}$(iii)$ the $s-1$ auxiliary routes have distinct colors from $L_{F}(v)$.
Every output route shares a $Q$-block with each of them, so its color is the unique remaining color of $L_{F}(v)$.
This establishes Claim~B.

\medskip

Now let $uv\in E(F)$.
At the junction of $uv$ the external edges of $O_{u,v}$ and $O_{v,u}$ at adjacent ports conflict by Lemma~{\ref{Lemma_blocks}}$(ii)$, regardless of the lists.
So $c(u)\not =c(v)$ and $c$ is an $L_{F}$-coloring of $F,$ a contradiction.
\end{proof}

Without the lists the situation is different.
$F$ has a proper coloring with $s$ colors, and such a coloring tells every route which color to carry.
It remains to check that the blocks can be colored consistently with these choices.

\begin{lemma}
\label{Lemma_color}
The graph $G_{k}(g)$ has a strong edge-coloring with $s$ colors.
\end{lemma}

\begin{proof}
Let $c$ be a proper coloring of $F$ by colors $1,\ldots,s$.
We define an edge-coloring $\varphi$ of $G_{k}(g)$.
We color the external edges of $O_{v,w}$ by $c(v)$ and the external edges of $A_{v,1},\ldots,A_{v,s-1}$ by the other colors, one per route.
Two routes sharing a $Q$-block then have distinct colors $\alpha,\beta$ (at a junction of $uv$ because $c(u)\not =c(v)$), and we color the $s-2$ internal edges of that $Q$-block bijectively by the other $s-2$ colors.

Consider a chain $B_{1},\ldots,B_{g}$ of $D$-blocks on a route of color $\alpha$ between a port $p$ of a $Q$-block and a port $p^{\prime}$ of the next one, and let $U=\{1,\ldots,s\}\setminus\{\alpha\}$.
The internal colors of a $Q$-block avoid the colors of both its routes, so $\Pi(p)$ and $\Pi(p^{\prime})$ are $(k-1)$-subsets of $U,$ $\left\vert U\right\vert =s-1$, and $2g+1\geq\ell_{0}(s-1,k-1)$.
By Lemma~{\ref{Lemma_walks}} there is a sequence $\Pi(p)=W_{0},W_{1},\ldots,W_{2g+1}=\Pi(p^{\prime})$ of $(k-1)$-subsets of $U$ in which consecutive sets are disjoint.
In $B_{i}$ we color the internal edges at $x_{0}$ by $W_{2i-1},$ those at $x_{1}$ by $W_{2i}$, and the remaining internal edges by the remaining colors of $U$.
So $\Pi(x_{0})=W_{2i-1}$ and $\Pi(x_{1})=W_{2i}$ in $B_{i}$.
The external edges of the chain join $p$ to $x_{0}$ of $B_{1},$ $x_{1}$ of $B_{i}$ to $x_{0}$ of $B_{i+1},$ and $x_{1}$ of $B_{g}$ to $p^{\prime}$.
At the two ends of each of them the sets $\Pi$ are consecutive sets $W_{j-1},W_{j}$, hence disjoint.

Thus in every block the internal edges have distinct colors avoiding the colors of its external edges, and $\Pi(p)\cap\Pi(q)=\emptyset$ for every external edge $pq$. 
We show that $\varphi$ is a strong edge-coloring.
Let $e,f$ be conflicting edges.
We distinguish three cases.

\medskip

\noindent\textbf{Case 1:}
\emph{$e$ and $f$ are internal.}
If they lie in the same block, they have distinct colors.
Otherwise, they are joined by an external edge $pq$ with $p\in e$ and $q\in f$, so $\varphi(e)\in\Pi(p)$ and $\varphi(f)\in\Pi(q),$ which are disjoint.

\medskip

\noindent\textbf{Case 2:}
\emph{$e$ is external and $f$ is internal.}
In this case $f$ is an internal edge of a block containing an end of $e,$ and internal colors of a block avoid the colors of its external edges.

\medskip

\noindent\textbf{Case 3:}
\emph{$e$ and $f$ are external.}
They are not adjacent, since every port has one external edge, so they are joined by an internal edge.
So they are at adjacent ports of a block.
But ports of a $D$-block are not adjacent, and adjacent ports of a $Q$-block belong to distinct routes, which have distinct colors.
\end{proof}

Now we are in a position to prove our main statement.
\bigskip

\begin{proof}[Proof of Theorem~{\ref{Tm_main}}]
For $g\geq g_{k}$ the graphs $G_{k}(g)$ are connected and $k$-regular by Observation \ref{Obs_basic}, and their orders grow with $g$.
By Lemma~{\ref{Lemma_color}} we have $\chi_{s}^{\prime}(G_{k}(g))=s$, and by Lemma~{\ref{Lemma_noL}} we have $\chi_{s,l}^{\prime}(G_{k}(g))>s$.
\end{proof}

The construction works for any connected graph $F$ with at least one edge, $\chi(F)\leq s$ and an assignment of lists of size exactly $s$ admitting no coloring.
If $F$ has $n_{F}$ vertices and $m_{F}$ edges, then $G_{k}(g)$ has $q=n_{F}\binom{s-1}{2}+(2s-1)m_{F}$ $Q$-blocks and $2gq$ $D$-blocks, hence $(k+1)(2g+1)q$ vertices.
For example, take $F=K_{3\ast5}$ and form the lists from three disjoint sets of three colors, using the three pairwise unions in each part, as in Lemma~{\ref{Lemma_F}}.
Every part needs two colors, so ten colors would be needed from a palette of nine. 
For $g=2$ this gives a cubic graph on $22\,800$ vertices.
Similarly, three disjoint sets of five colors give lists of size $10$ on $K_{3\ast8}$, and sixteen colors would be needed from fifteen.
This gives a $4$-regular graph on $141\,300$ vertices for $g=2$ and on $84\,780$ vertices for $g=1$.

\section{Cubic graphs with strong chromatic index \texorpdfstring{$7$}{7}}
\label{Sec_seven}

To obtain cubic graphs with strong chromatic index $7$, we replace the blocks of Section \ref{Sec_construction} by the following two graphs.
A \emph{block} is now a subcubic graph $B$ in which the vertices of degree $2$ are the ports.
As before, every port gets one external edge.
Let $D_{7}$ be the graph obtained from two disjoint copies of $K_{2,3}$ by joining two vertices of degree $2$ of the first copy to two vertices of degree $2$ of the second copy by a matching.
The remaining vertex of degree $2$ in each copy is a port.
Let $Q_{7}$ be obtained from three disjoint $4$-cycles $x_{0}x_{4}x_{1}x_{8}$, $x_{2}x_{7}x_{3}x_{11}$ and $x_{5}x_{6}x_{10}x_{9}$ by adding the edges $x_{4}x_{5},x_{8}x_{9},x_{6}x_{7}$ and $x_{10}x_{11}$.
Its ports are $x_{0},x_{1},x_{2},x_{3}$.

\begin{figure}[htb]
\centering
\begin{tikzpicture}[scale=1.0]
\node[pt] (4) at (0,0) {};
\node[v] (0) at (1.2,0.9) {}; \node[v] (6) at (1.2,-0.9) {};
\node[v] (1) at (2.4,0.9) {}; \node[v] (7) at (2.4,-0.9) {};
\node[v] (2) at (3.8,0.9) {}; \node[v] (8) at (3.8,-0.9) {};
\node[v] (3) at (5.0,0.9) {}; \node[v] (9) at (5.0,-0.9) {};
\node[pt] (5) at (6.2,0) {};
\draw (4)--(0) (4)--(6) (0)--(1) (0)--(7) (6)--(1) (6)--(7);
\draw (3)--(2) (3)--(8) (9)--(2) (9)--(8) (3)--(5) (9)--(5);
\draw (1)--(2) (7)--(8);
\foreach \n/\p in {4/left,5/right,0/above,6/below,1/above,7/below,2/above,8/below,3/above,9/below}
  \node[lab,\p] at (\n) {$\n$};
\node at (3.1,-1.75) {$D_{7}$};
\end{tikzpicture}
\qquad
\begin{tikzpicture}[scale=1.0]
\node[pt] (x0) at (-3.4,0) {}; \node[v] (y0) at (-2.2,0.9) {};
\node[pt] (x1) at (-1.6,0) {}; \node[v] (z0) at (-2.2,-0.9) {};
\node[v] (w1) at (-0.6,0.6) {}; \node[v] (w2) at (0.6,0.6) {};
\node[v] (w3) at (0.6,-0.6) {}; \node[v] (w4) at (-0.6,-0.6) {};
\node[pt] (x2) at (1.6,0) {}; \node[v] (y1) at (2.2,-0.9) {};
\node[pt] (x3) at (3.4,0) {}; \node[v] (z1) at (2.2,0.9) {};
\draw (x0)--(y0)--(x1)--(z0)--(x0);
\draw (w1)--(w2)--(w3)--(w4)--(w1);
\draw (x2)--(y1)--(x3)--(z1)--(x2);
\draw (y0)--(w1) (z0)--(w4) (y1)--(w3) (z1)--(w2);
\node[lab,left] at (x0) {$0$}; \node[lab,above] at (y0) {$4$};
\node[lab,below=1pt] at (x1) {$1$}; \node[lab,below] at (z0) {$8$};
\node[lab,above] at (w1) {$5$}; \node[lab,above] at (w2) {$6$};
\node[lab,below] at (w3) {$a$}; \node[lab,below] at (w4) {$9$};
\node[lab,below=1pt] at (x2) {$2$}; \node[lab,below] at (y1) {$b$};
\node[lab,right] at (x3) {$3$}; \node[lab,above] at (z1) {$7$};
\node at (0,-1.75) {$Q_{7}$};
\end{tikzpicture}
\caption{The blocks $D_{7}$ and $Q_{7}$ with the labelings used in the proofs. 
Ports are drawn as squares and external edges are omitted.
In $D_{7}$ the ports are $x_{0}=4$ and $x_{1}=5$.
In $Q_{7}$ the ports are $x_{0},x_{1},x_{2},x_{3}=0,1,2,3$.}
\label{Fig_seven}
\end{figure}
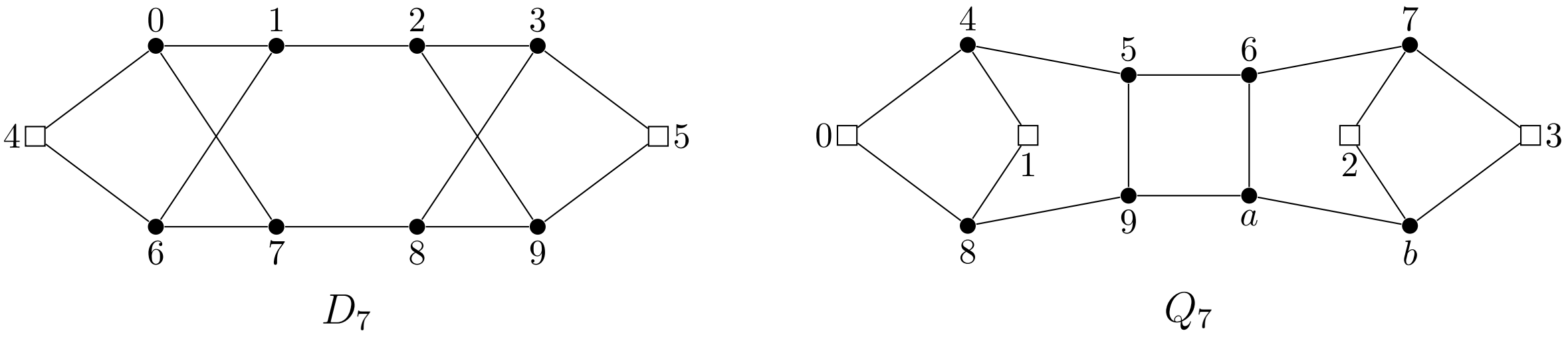

In the proofs we use the following labelings.
The graph $D_{7}$ has vertex\ set $\{0,\ldots,9\}$ and edges
$$
40,01,12,23,35,46,67,78,89,95,07,16,29,38,
$$
so the edges between $\{0,6\}$ and $\{1,4,7\}$ form one copy of $K_{2,3}$, the
edges between $\{3,9\}$ and $\{2,5,8\}$ the other one.
These two halves are joined by edges $12$ and $78$, and the ports are $x_{0}=4$ and $x_{1}=5$.
The graph $Q_{7}$ has vertex set $\{0,\ldots,11\}$ and edges
$$
04,45,56,67,73,08,89,9a,ab,b3,41,18,59,6a,72,2b,
$$
where $a$ and $b$ stand for the vertices $10$ and $11$.
Here $x_{i}=i$, $0\le i\le 11$, see Figure~{\ref{Fig_seven}}.

Both graphs are connected, their ports are exactly their vertices of degree $2$, and no two ports are adjacent.
The permutation $(0\,2)(1\,3)(4\,7)(8\,b)(5\,6)(9\,a)$ is an automorphism of $Q_{7}$ which swaps the two outer $4$-cycles.

In the following lemma, the blocks are considered together with their external edges, which end in distinct vertices outside the block.
Since conflicts in a subgraph are conflicts in the whole graph, $(B0)$ and $(B1)$ below hold in every graph containing the block in this way.

\begin{lemma}
\label{Lemma_seven}
The following statements hold:

\begin{itemize}
\item[\textrm{(B0)}]
Each of $D_{7}$ and $Q_{7}$ contains $7$ pairwise conflicting edges.

\item[\textrm{(B1)}]
If all internal and external edges of $D_{7}$ $($resp. $Q_{7})$ have the same list of size $7$, then in every strong $L$-edge-coloring the two external edges of $D_{7}$ are colored equally $($resp. the external edges of $Q_{7}$ at $x_{0},x_{1}$ have one color and those at $x_{2},x_{3}$ a different color$)$.

\item[\textrm{(B2)}]
For every color $\alpha\in\{1,\ldots,7\}$ and every $2$-subset $A$ of $U=\{1,\ldots,7\}\setminus\{\alpha\}$ there is a strong $7$-edge-coloring of $D_{7}$ in which both external edges have color $\alpha$ and $\Pi(x_{0})=\Pi(x_{1})=A$.
Moreover, $Q_{7}$ has a strong $7$-edge-coloring in which the external edges at $x_{0},x_{1}$ have color $1$ and those at $x_{2},x_{3}$ color $2$.
\end{itemize}
\end{lemma}

\begin{proof}
Let $e_{p}$ denote the external edge at a port $p$.
Two edges of $K_{2,3}$ either share a vertex or are joined by an edge, so they conflict.

$(B0),(B1)$
In $D_{7},$ let $E_{A}$ be the six edges of the half $K_{2,3}$ containing the port $4$, and $E_{B}$ the six edges of the other half.
All edges of $E_{A}$ are incident with $0$ or $6$, so they all conflict with $e_{4}$.
They also conflict with $12$ and $78$, since $0$ and $6$ are adjacent to $1$ and $7$.
Similarly, $e_{5}$, $12$ and $78$ conflict with all edges of $E_{B}$.
Hence $E_{A}\cup\{12\}$ are $7$ pairwise conflicting edges.
If all lists are equal of size $7$, then $E_{A}$ uses six colors and $e_{4}$ and $12$ get the remaining color.
Likewise $e_{5}$ and $12$ get the color missing on $E_{B}$.
So $e_{4}$ and $e_{5}$ are colored equally.

In $Q_{7}$ the edges $04,08,14,18,45,89,59$ pairwise conflict, see Figure~{\ref{Fig_seven}}.
Any two of these seven edges share a vertex or are joined by an edge.
With equal lists of size $7$ they use all colors, and since $e_{0}$ and $e_{1}$ conflict with all of them up to $59$, both get the color of $59$.
By the automorphism, $e_{2}$ and $e_{3}$ get the color of $6a$, which differs from the color of $59$ since these two edges are joined by an edge.

\medskip

$(B2)$
In $D_{7}$ color $e_{4},e_{5},12,78$ by $\alpha$.
These four edges pairwise do not conflict.
Color the two edges at $4$ and the two edges at $5$ by the two colors of $A$, and let $U\setminus A=S\cup S^{\prime}$ with $\left\vert S\right\vert =\left\vert S^{\prime}\right\vert =2$.
Color the edges of $E_{A}$ at $1$ and the edges of $E_{B}$ at $8$ by $S$, and the edges of $E_{A}$ at $7$ and the edges of $E_{B}$ at $2$ by $S^{\prime}$.
The edges of $E_{A}$ (resp. $E_{B}$) get distinct colors of $U,$ and an edge of $E_{A}$ conflicts with an edge of $E_{B}$ only if they are joined by $12$ or $78$,
i.e. only if they are at $1$ and $2$, or at $7$ and $8$.
Since these pairs get the disjoint sets $S,S^{\prime}$, the coloring is strong.
For $Q_{7}$ one may verify directly that the coloring
\begin{gather*}
04\mapsto2,\ 08\mapsto6,\ 14\mapsto7,\ 18\mapsto3,\ 27\mapsto7,\ 2b\mapsto
1,\ 37\mapsto4,\ 3b\mapsto6,\\
45\mapsto5,\ 56\mapsto6,\ 67\mapsto3,\ 89\mapsto4,\ 9a\mapsto7,\ ab\mapsto
5,\ 59\mapsto1,\ 6a\mapsto2
\end{gather*}
together with $e_{0},e_{1}\mapsto1$ and $e_{2},e_{3}\mapsto2$ is strong.
\end{proof}

Statements (B0) and (B1) take over the role of Lemma \ref{Lemma_blocks}, and (B2) provides the colorings needed to extend a coloring along the routes.
The only difference is that the ports of $Q_{7}$ are not adjacent, so the edges of junctions cannot have completely arbitrary lists.

\begin{theorem}
\label{Tm_seven}
There are infinitely many connected cubic graphs $G$ with $\chi_{s}^{\prime}(G)=7<\chi_{s,l}^{\prime}(G)$.
\end{theorem}

\begin{proof}
We repeat the construction of Section \ref{Sec_construction} with $s=7$ (Lemma~{\ref{Lemma_F}} only needs $s\geq6$), the blocks $D_{7}$ and $Q_{7}$ instead of $D$-blocks and $Q$-blocks, $F=K_{3\ast7}$ with the lists $L_{F}$ of Lemma \ref{Lemma_F}, and any $g\geq1$.
The lists are as in Section~{\ref{Sec_construction}} up to the junctions.
Thus, for every vertex $v$ of $F$, the external edges of all routes of the zone of $v$, all edges of the copies of $D_{7}$ on their chains, and the internal edges of the copies of $Q_{7}$ visited by two routes of the zone get the list $L_{F}(v)$. However, the internal edges of the copy of $Q_7$ which is the junction of $uv$ either all get the list $L_{F}(u)$ or all get the list $L_{F}(v)$.
Notice that the external edges of the junction of $uv$ which lie on $O_{u,v}$ have the list $L_{F}(u)$, while those lying on $O_{v,u}$ have the list $L_{F}(v)$.
The argument of Observation \ref{Obs_basic} shows that $G$ is simple,
connected and cubic, with the external edges of each block ending in
distinct other blocks. Lemma \ref{Lemma_seven} therefore applies, and (B0)
gives $\chi_{s}^{\prime}(G)\geq7$.

Assume to the contrary that $G$ has a strong $L$-edge-coloring $\varphi$.
Claims A and B in the proof of Lemma \ref{Lemma_noL} remain valid with (B1) in place of Lemma~{\ref{Lemma_blocks}}$(iii)$.
So all output routes of a zone of $v$ get the same color, say $c(v)$.
Since no two ports of $Q_{7}$ are adjacent, Lemma~{\ref{Lemma_blocks}}$(ii)$ cannot be used.
Nevertheless, every junction forces the output routes which cross it to receive different colors.
The reason is that if output routes $O_{u,v}$ and $O_{v,u}$ both get the same color, then all external edges of this copy of $Q_7$ receive the same color.
But that means that all edges of $Q_7$, together with the external ones, are colored by colors of a single list which contradicts (B1).
Thus $c(u)\neq c(v)$ for every edge $uv$ of $F$, and $c$ is an $L_{F}$-coloring of $F$, which contradicts Lemma~{\ref{Lemma_F}}.

For a strong $7$-edge-coloring we color the routes as in the proof of Lemma~{\ref{Lemma_color}}.
Every copy of $Q_{7}$ is colored as in (B2) with the colors permuted so that its external edges get the colors of its two routes, and then we extend the coloring along the chains of copies of $D_{7}$.
Each block coloring is strong when its external edges are included.
Thus every conflicting pair consisting of an external edge and an internal edge receives distinct colors.
Two external edges cannot conflict either, since no two ports of either block are adjacent.
So analogously as in Case~1 of Lemma~{\ref{Lemma_color}}, it remains to ensure $\Pi(p)\cap\Pi(q)=\emptyset$ for every external edge $pq$.

Consider a chain $B_{1},\ldots,B_{g}$ of copies of $D_{7}$ on a route of color $\alpha$ between ports $p$ and $p^{\prime}$ of copies of $Q_{7},$ and let $U=\{1,\ldots,7\}\setminus \{\alpha\}$.
Notice that $\Pi(p),\Pi(p^{\prime})$ are $2$-subsets of $U$.
We choose $2$-subsets $A_{1},\ldots,A_{g}$ of $U$ such that $A_{1}\cap\Pi(p)=\emptyset$, $A_{g}\cap\Pi(p^{\prime})=\emptyset$ and $A_{i}\cap
A_{i+1}=\emptyset$ for $1\leq i<g$.
For $g=1$, choose $A_{1}$ outside $\Pi(p)\cup\Pi(p^{\prime})$.
For $g>1$, choose $A_{1},\ldots,A_{g-1}$ successively, avoiding the preceding set (or $\Pi(p)$ at the first step), and then choose $A_{g}$ outside $A_{g-1}\cup\Pi(p^{\prime})$.
At each step at least two of the six colors of $U$ are available. By (B2), every $B_{i}$ can be colored with $\Pi(x_{0})=\Pi(x_{1})=A_{i}$.
Hence $\chi_{s}^{\prime}(G)=7<\chi _{s,l}^{\prime}(G)$, and since the order of $G$ grows with $g,$ we obtain infinitely many such graphs.
\end{proof}

For $g=1$ the graph of Theorem~{\ref{Tm_seven}} has $88\,704$ vertices.
We remark that this type of construction cannot be carried out for $t\ge 8$.
The reason is that for $t\geq8$ colors no block of any size forces equal colors on its two external edges.
Let $B$ be a block with two ports $p,q$, and consider a strong edge-coloring of $B$ with its external edges $e_{p},e_{q}$ from lists of size $t\geq8$.
The edge $e_{p}$ conflicts with at most $6$ internal edges, namely the two internal edges at $p$ and the at most four further edges at the two neighbors of $p$ in $B,$ so at least two colors of its list are not used on them.
The same holds for $e_{q}$.
Hence $e_{p}$ and $e_{q}$ can always be colored, each with at least two colors.
For $k$-regular graphs the same argument shows that an external edge conflicts with at most $k(k-1)$ internal edges, so this kind of forcing is possible only for $t\leq k^{2}-k+1$.
For $k=3$ this bound is attained by $D_{7}.$ Notice that $\chi_{s}^{\prime}(G)=10$ implies $\chi_{s,l}^{\prime}(G)=10$ for subcubic $G$ by \cite{LMSS}.

\section{A cubic graph on \texorpdfstring{$14$}{14} vertices}
\label{Sec_14}
The graph of Theorem~{\ref{Tm_main}} for $k=3$ and $g=2$ is very large.
Here we present a connected cubic graph on $14$ vertices with $\chi_{s}^{\prime}=6<\chi_{s,l}^{\prime}$.

\begin{figure}[htb]
\centering
\begin{tikzpicture}[scale=0.95,
  v/.style={circle,fill=black,inner sep=1.6pt},
  lab/.style={font=\footnotesize},
  ab/.style={very thick},
  ac/.style={very thick,dashed}]
\foreach \n/\x/\y in {5/-1/1, 0/-1/0, 4/-1/-1, 1/1/1, 3/1/0, 2/1/-1,
  9/-2/2, 6/2/2, 8/-2/-2, 7/2/-2, 13/0/2.7, 11/0/-2.7, 12/-3.2/0, 10/3.2/0}
  \node[v] (n\n) at (\x,\y) {};
\draw (n5)--(n1) (n0)--(n3) (n4)--(n2) (n5)--(n0)--(n4) (n1)--(n3)--(n2)
      (n5)--(n9) (n1)--(n6) (n4)--(n8) (n2)--(n7);
\draw[ab] (n6)--(n10) (n6)--(n13) (n7)--(n10) (n7)--(n11);
\draw[ac] (n8)--(n11) (n8)--(n12) (n9)--(n12) (n9)--(n13);
\draw[ab] (n12) .. controls (-3.6,4.6) and (3.6,4.6) .. (n10);
\draw[ac] (n13) .. controls (5.6,4.1) and (5.6,-4.1) .. (n11);
\foreach \n/\p in {5/above, 0/left, 4/below, 1/above, 3/right, 2/below,
  9/above left, 6/above right, 8/below left, 7/below right, 13/below, 11/above, 12/left, 10/right}
  \node[lab,\p] at (n\n) {$\n$};
\end{tikzpicture}
\caption{The graph $G_{14}$.
Thin edges (the graph $H$) have the list $B\cup C$, thick solid edges the list $A\cup B$, and thick dashed edges the list $A\cup C$.}
\label{Fig_14}
\end{figure}
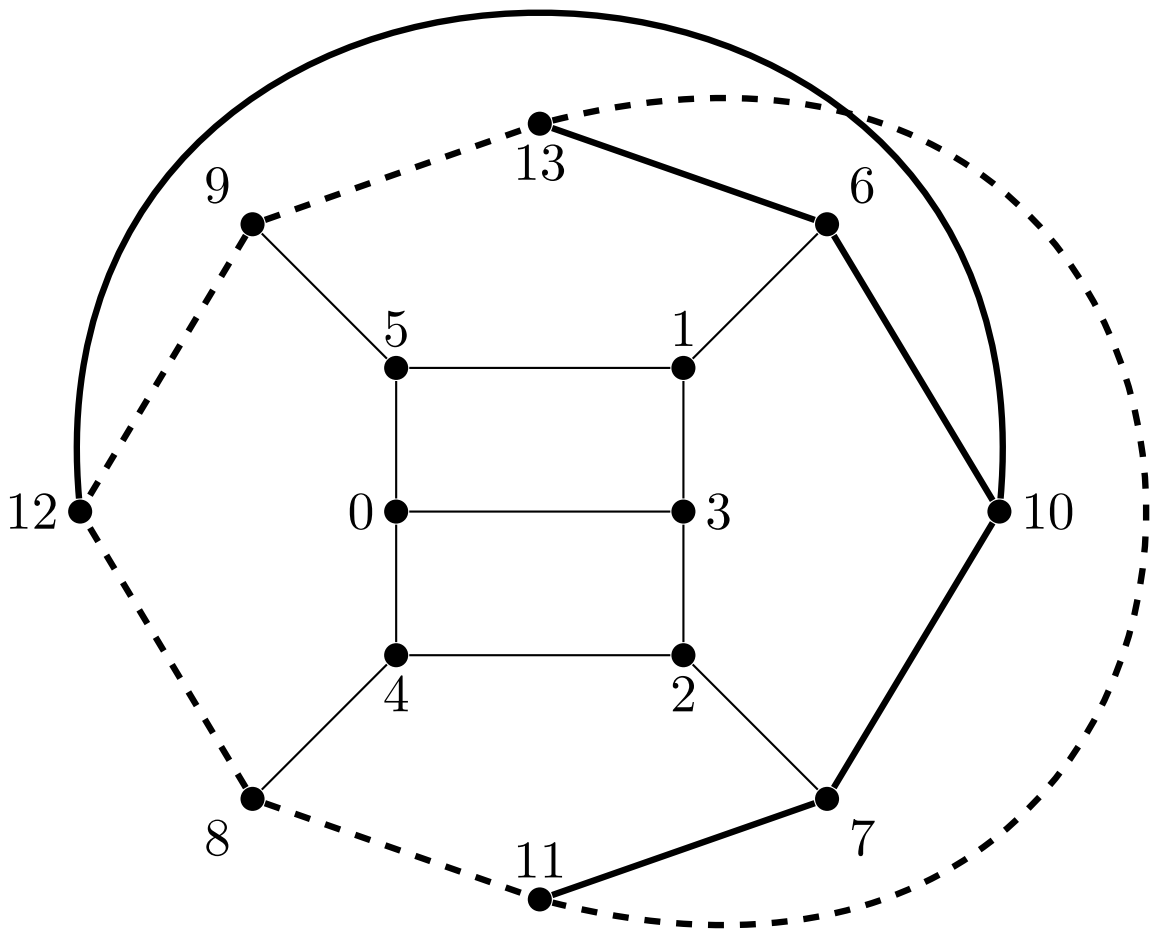

Let $H$ be a graph on $\{0,\ldots,9\}$ with $11$ edges
$$
0\,3,\ 0\,4,\ 0\,5,\ 1\,3,\ 1\,5,\ 1\,6,\ 2\,3,\ 2\,4,\ 2\,7,\ 4\,8,\ 5\,9.
$$
Thus $H$ consists of $K_{3,3}$ with parts $\{0,1,2\}$ and $\{3,4,5\}$ minus the edges $1\,4$ and $2\,5$, together with the pendant edges $1\,6$, $2\,7$, $4\,8$, $5\,9$.
Let $\Psi$ be a graph on $\{6,\ldots,13\}$ with $10$ edges
$$
6\,10,\ 6\,13,\ 7\,10,\ 7\,11,\ 8\,11,\ 8\,12,\ 9\,12,\ 9\,13,\ 10\,12,\ 11\,13.
$$
It is an $8$-cycle $6\,10\,7\,11\,8\,12\,9\,13$ with two chords $10\,12$ and $11\,13$.
The graph $G_{14}=H\cup\Psi$ is connected and cubic, with $21$ edges, see Figure~{\ref{Fig_14}}.

\begin{lemma}
\label{L_H}
In every strong edge-coloring of $G_{14}$ that uses at most six colors on $E(H)$, the color classes restricted to $E(H)$ are
$$
\{0\,3\},\ \{0\,4,\ 1\,6\},\ \{0\,5,\ 2\,7\},\ \{1\,3,\ 4\,8\},\ \{2\,3,\ 5\,9\},\ \{1\,5,\ 2\,4\}.
$$
\end{lemma}

\begin{proof}
No edge of $\Psi$ joins two of the vertices $6,7,8,9$, so two edges of $H$ conflict in $G_{14}$ if and only if they conflict in $H$.
Any two of the seven edges of $K_{3,3}-\{1\,4,2\,5\}$ conflict, except $1\,5$ and $2\,4$.
Hence these seven edges use all six colors and $1\,5$ and $2\,4$ have the same color.
The edge $1\,6$ conflicts with $0\,3,0\,5,1\,3,1\,5,2\,3$, so it has the color of $0\,4$.
By symmetry, $2\,7$ has the color of $0\,5$, $4\,8$ has the color of $1\,3$, and $5\,9$ has the color of $2\,3$.
\end{proof}

A direct check gives the following two facts about $\Psi$.
\begin{itemize}
\item[(P1)]
Any two edges of $\Psi$ conflict, except the two edges in each of the five pairs
$$
\{6\,10,\ 8\,11\},\ \{6\,13,\ 8\,12\},\ \{7\,10,\ 9\,13\},\ \{7\,11,\ 9\,12\},\ \{10\,12,\ 11\,13\}.
$$
\item[(P2)]
For every edge $e$ of $\Psi$, exactly two of the six classes of Lemma~\ref{L_H} contain no edge that conflicts with $e$, namely $\{0\,3\}$ and one more class.
This class is the same for both edges of a pair of (P1).
In the order of (P1) it is
$$
\{2\,3,\ 5\,9\},\ \{0\,5,\ 2\,7\},\ \{1\,3,\ 4\,8\},\ \{0\,4,\ 1\,6\},\ \{1\,5,\ 2\,4\}.
$$
\end{itemize}

\begin{theorem}
\label{T_14}
The graph $G_{14}$ satisfies $\chi_{s}^{\prime}(G_{14})=6<\chi_{s,l}^{\prime}(G_{14})$.
\end{theorem}

\begin{proof}
The edges $0\,3,0\,4,0\,5,1\,3,1\,5,2\,3$ pairwise conflict, so $\chi_{s}^{\prime}(G_{14})\geq6$.
The following are the color classes of a strong $6$-edge-coloring of $G_{14}$:
$$
\begin{array}{ll}
C_1=\{0\,3\}, &
C_2=\{1\,5,\ 2\,4,\ 10\,12,\ 11\,13\}, \\
C_3=\{0\,4,\ 1\,6,\ 7\,11,\ 9\,12\}, &
C_4=\{0\,5,\ 2\,7,\ 6\,13,\ 8\,12\}, \\
C_5=\{1\,3,\ 4\,8,\ 7\,10,\ 9\,13\}, &
C_6=\{2\,3,\ 5\,9,\ 6\,10,\ 8\,11\}.
\end{array}
$$

For the lists, let $A=\{1,2,3\}$, $B=\{4,5,6\}$ and $C=\{7,8,9\}$.
Every edge of $H$ gets the list $B\cup C$, and the edges of $\Psi$ get the lists
$$
\begin{array}{ll}
A\cup B: & 6\,10,\ 6\,13,\ 7\,10,\ 7\,11,\ 10\,12,\\
A\cup C: & 8\,11,\ 8\,12,\ 9\,12,\ 9\,13,\ 11\,13.
\end{array}
$$
Denote this list assignment by $L$.
Notice that in each pair of (P1) one edge has the list $A\cup B$ and the other one the list $A\cup C$.

Suppose that $\varphi$ is a strong $L$-edge-coloring.
By Lemma~\ref{L_H}, the edges of $H$ form six classes, which get the six colors of $B\cup C$.
By (P1), an edge of $\Psi$ with a color of $A$ shares this color at most with the other edge of its pair.
Since $|A|=3$, at most three of the five pairs contain an edge with a color of $A$.
So there are two pairs whose four edges all get colors from $B\cup C$.
By (P2), every edge of such a pair has the color of $0\,3$ or the color of the class assigned to the pair.
The two edges of a pair have their colors in $B$ and in $C$, respectively, so their colors are distinct.
Thus one of them has the color $\varphi(0\,3)$.
Hence two edges from different pairs have the color $\varphi(0\,3)$, but by (P1) they conflict, a contradiction.
\end{proof}

By a theorem of Noel, Reed and Wu \cite{NoelReedWu}, a graph $X$ with $\left\vert V(X)\right\vert \leq2\chi(X)+1$ is chromatic-choosable.
Applying this to $X=L(G)^{2},$ the square of the line graph, a cubic graph $G$ with $\chi_{s}^{\prime}(G)=6<\chi_{s,l}^{\prime}(G)$ must have $\left\vert E(G)\right\vert \geq14$.
Since $\left\vert E(G)\right\vert =3\left\vert V(G)\right\vert /2$, it has at least ten vertices.
Hence the smallest order of a connected cubic graph $G$ with $\chi_{s}^{\prime}(G)=6<\chi_{s,l}^{\prime}(G)$ lies between $10$ and $14$.

\section{Concluding remarks}
\label{Sec_concluding}

Examples of \cite{LMSS} and our results together give infinite families of connected cubic graphs whose list strong chromatic index exceeds their strong chromatic index for each value $5,6,7$ of the latter.
Since $\chi_{s,l}^{\prime}(G)\leq10$ for subcubic $G$ \cite{LMSS}, the remaining possible values are $8$ and $9$.

\begin{problem}
For which $t\in\{8,9\}$ are there infinitely many connected cubic graphs $G$ with $\chi_{s}^{\prime}(G)=t<\chi_{s,l}^{\prime}(G)$?
\end{problem}

If regularity is not required, Question \ref{Ques_65} also has a positive answer for $\chi_{s}^{\prime}=k+1,$ the smallest possible value for a connected graph of maximum degree $k$ other than a star.
For $k\geq 5$, two stars with $k$ leaves joined by a partial matching, with a path attached, give such examples, using the choosability results of Hasanvand \cite[Corollaries 3.8 and 3.10, Theorem 5.8]{Hasanvand}.

\bigskip

\medskip\noindent\textbf{Acknowledgments.}~~M. Knor acknowledges partial
support by Slovak research grants APVV-23-0076, APVV-22-0005, VEGA 1/0069/23
and VEGA 1/0011/25. R. \v{S}krekovski acknowledges partial support by ARIS
research program P1-0383.

\bigskip\noindent\textbf{Declaration of AI use.}~~The authors used the AI
assistant Claude (Anthropic) in all stages of the preparation of this paper.
The authors have carefully read the paper and checked the
correctness of all results, and they take full responsibility for its
content.

\end{document}